\documentclass[a4paper,11pt]{article}
\usepackage[T1]{fontenc}
\usepackage{lmodern,amsmath,amssymb,amsthm,booktabs,microtype}
\usepackage[left=24mm,right=24mm,top=18mm,bottom=20mm]{geometry}
\usepackage[hidelinks,pdftitle={Enumerating the Circular Rich Words}]{hyperref}
\newtheorem{theorem}{Theorem}
\newtheorem{corollary}[theorem]{Corollary}
\newtheorem{lemma}[theorem]{Lemma}
\newcommand{\Fac}{\operatorname{Fac}}
\newcommand{\Pal}{\operatorname{Pal}}
\newcommand{\rev}{\mathrm R}
\newcommand{\eps}{\varepsilon}
\newcommand{\wordalph}{\operatorname{Alph}}
\title{Enumerating the Circular Rich Words}
\author{Shuo Li\\[0.5em]
\small Hangzhou International Innovation Institute,\\
\small Beihang University, Hangzhou, China}
\date{}
\begin{document}
\maketitle

\begin{abstract}
Let $M(n)$ be the maximal number of distinct palindromes that a circular word of length $n$ can contain. A circular word $[w]$ is called \textit{rich} if it contains exactly $M(|w|)$ distinct palindromes. We first prove that all circular rich words must contain exactly $2$ distinct letters and have a unique representation by a terminal circular word and a sequence of binary morphisms. Then we give a precise counting function for the number of circular rich words on a fixed alphabet. Third, we prove that every linear representative of a circular rich word is rich.
\end{abstract}

\section{Introduction and preliminaries}
Let \(A\) be a finite
\textit{alphabet} and let \(w=w_1\cdots w_n\in A^*\) be a \textit{(linear) word}. Write
\[
 |w|_a=\#\{i:w_i=a\},\qquad
 \wordalph(w)=\{w_1,\ldots,w_n\},\qquad
 w[i,j]=w_i\cdots w_j.
\]
The \textit{length} of \(w\) is \(|w|=n\), its \textit{reversal} is \(w^\rev=w_n\cdots w_1\), and the \textit{empty word} is \(\eps\). A \textit{palindrome} is a word satisfying $w=w^R$. Write \(\Fac_j(w)\) for the set of \textit{factors}
of length \(j\), with \(\Fac_0(w)=\{\eps\}\), and \(\Fac(w)=\bigcup_j\Fac_j(w)\).
For \(w\ne\eps\), its \textit{circular word} is the \textit{conjugacy class}
\(W=[w]=\{vu:w=uv\}\). Put \(W^\rev=[w^\rev]\) and
\[
 \Fac(W)=\bigcup_{v\in W}\Fac(v).
\]
For a linear word \(w\), put
\[
 \operatorname{pal}(w)=\{p\in\Fac(w):p=p^\rev,\ p\ne\eps\},
 \qquad \Pal(w)=|\operatorname{pal}(w)|.
\]

For a circular word \([w]\), put
\[
 \operatorname{pal}([w])=\bigcup_{v\in [w]}\operatorname{pal}(v),
 \qquad \Pal([w])=|\operatorname{pal}([w])|.
\]
Define \(|[w]|,|[w]|_a\)
and \(\wordalph([w])\) to be those of any $v \in[w]$. Throughout,
\(*\) denotes a letter outside the alphabet in use when inserted into a word.

The study of linear rich words can date back to Droubay, Justin and Pirillo. In~\cite{djp}, they proved that \(\Pal(w)\le |w|\).
Brlek, Hamel, Nivat and Reutenauer~\cite{bhnr} called the words
attaining equality \emph{full}. Glen, Justin, Widmer and
Zamboni~\cite{gjwz} introduced the term \emph{rich} and characterized
these words by complete returns: a word is rich if and only if each
factor beginning and ending with a nonempty palindrome \(p\) and
containing exactly two occurrences of \(p\) is a palindrome.

The circular rich words are first defined and studied by Simpsom. Let \(M(n)=\max_{|w|=n}\Pal([w])\), Simpson~\cite[Open Question~(2)]{simpson} asked whether his examples in
the three residue classes modulo three attain \(M(n)\), and proposed
calling the maximizers \emph{circularly rich}. Li and
Song~\cite[Theorem~30]{ls} proved
\[
 M(n)=\lfloor5n/3\rfloor-2\qquad(n\ge11)
\]
and gave a binary example for each such \(n\). 

Enumerating the rich words of a given length is difficult. Let \(R_q(n)\) count rich linear words over a fixed \(q\)-letter
alphabet. Guo, Shallit and Shur~\cite{gss} obtained
\(\log R_2(n)=\Omega(\sqrt n)\), and Rukavicka~\cite{ruk} proved
\(\log R_q(n)=o(n)\) for fixed \(q\). Gabri\'c~\cite{gabric} proved
\(\log R_2(n)=\Theta(n^{2/3})\). The linear enumeration remains open
in exact form. However, counting circular rich words is much easier. 

Before stating our result, let us define the following notation. On \(\{0,1\}\), the standard Sturmian morphisms~\cite{deluca} are defined by \(L_i(i)=i\), \(L_i(j)=ij\) for \(j=1-i\). Set
\(L_{i_1\cdots i_r}=L_{i_r}\cdots L_{i_1}\), \(L_\eps=\mathrm{id}\).
A binary circular word is called \emph{terminal} if it contains both \(00\) and \(11\).
Let \(\sigma\) be a length-$1$ morphism exchanging \(0,1\), and put
\[
 \mathcal O(u)=\{[u],[u^\rev],[\sigma(u)],[\sigma(u^\rev)]\}.
\]

\begin{theorem}\label{main}
Every circularly rich word of length \(n\ge17\) uses exactly two letters.
Fix these letters as \(0,1\), and let \(\mathcal E_n\) be the set of
circularly rich conjugacy classes of length \(n\) on this alphabet.
For each terminal class \(T\) below, let \(\mathcal A(T)\) be the indicated
set of sequences. When \(|T|>6\), let \(i\) be the more frequent letter
of \(T\) and put \(j=1-i\).
\[
\begin{array}{c|l}
 T & \mathcal A(T)\\\hline
 T\in\mathcal O(001011) & \{0,1\}^*\\
 T\in\mathcal O(0001011)\cup\mathcal O(0000100011)
   & \{i^k:k\ge0\}\\
 T\in\mathcal O(00010011) & \{i^k,\ i^k j:k\ge0\}
\end{array}
\]
For each \(n\ge17\), the map
\[
 \{(T,\alpha):T\text{ in the table},\
       \alpha\in\mathcal A(T),\ |L_\alpha T|=n\}
 \ \longrightarrow\ \mathcal E_n,\qquad (T,\alpha)\longmapsto L_\alpha T
\]
is a bijection. Thus \(W\) determines both its terminal class and its
sequence of morphisms.
\end{theorem}

Let \(E_q(n)\) count circularly rich conjugacy classes on a fixed
alphabet of \(q\ge2\) letters.
\begin{corollary}\label{count}
For \(n\ge17\),
\[
 E_q(n)=\binom q2 E_2(n),\qquad
 E_2(n)=\begin{cases}
 2\varphi(m),&n=3m,\\
 4,&n\equiv2\pmod3,\\
 8,&n\equiv4\pmod6,\\
 12,&n\equiv1\pmod6,
 \end{cases}
\]
where \(\varphi\) is Euler's totient function.
\end{corollary}

Section~2 reduces the problem to two letters. In Section~\ref{binary}
we classify the terminal words by their gap lengths. Section~\ref{classification} proves the theorem and its corollary
and proves that the linear representatives of circular rich words are also rich. Section~\ref{short} gives the counts
for \(n<17\).

\subsection*{Preliminaries}
Let \(W=[w]\), \(n=|w|\ge1\) and \(L=\lfloor2n/3\rfloor\).
Write \(\Fac_i(W)=\{u\in\Fac(W):|u|=i\}\).
A nonempty word is \emph{primitive} if it is not a proper power.

\begin{lemma}[Li and Song, {\cite[Lemma~35]{lsfirst}}]\label{reflection}
\[
 W=W^\rev\quad\Longleftrightarrow\quad
 w=uv\quad\text{for some palindromes }u,v\in A^* .
\]
In particular, if \(W\ne W^\rev\), every palindromic factor of
\(w^\omega\) has length at most \(n-2\).
\end{lemma}

\begin{lemma}[Li and Song, {\cite[Section~6]{ls}}]\label{lsfacts}
For \(n\ge11\),
\[
 \begin{aligned}
 M(n)&=n+L-2,\\
 w\text{ a proper power or }W=W^\rev
 &\ \Longrightarrow\ \Pal(W)\le\lfloor3n/2\rfloor,\\
 w\text{ primitive and }\Fac_L(W)\text{ closed under reversal}
 &\ \Longrightarrow\ W=W^\rev .
 \end{aligned}
\]
In particular, for \(n\ge17\), every circularly rich word is primitive
and distinct from its reversal.
\end{lemma}

These are Theorem~30, Lemmas~17--18 and Proposition~26
(\(k=L-1\), p.~20) of~\cite{ls}, respectively.

\paragraph{Reflective Rauzy graphs.}
For a linear or circular word \(X\), put
\[
 [u]_R=\{u,u^\rev\},\qquad
 \Fac_i^\rev(X)=\{[u]_R:u\in\Fac_i(X)\},\qquad
 f_i(X)=|\Fac_i^\rev(X)|.
\]
For \(1\le i<|X|\), let \(K_i(X)\) be the undirected \emph{reflective Rauzy graph} with vertex set $V(K_i(X))$ and edge set $E(K_i(X))$ given, respectively, by
\[
 V(K_i(X))=\Fac_i^\rev(X),\qquad E(K_i(X))=\Fac_{i+1}^\rev(X),
\]
such that each edge \([u]_R\) joins \([u[1,i]]_R\) and \([u[2,i+1]]_R\). For more details on the reflective Rauzy graph, see \cite[Section~3.3]{ls}. 

\begin{lemma}[{\cite[Section~3.3 and Lemma~4]{ls}}]\label{rrg}
The graph \(K_i(X)\) is connected. Its loops correspond bijectively
to the palindromic factors of length \(i+1\) in \(X\).
\end{lemma}

Let \(e_i(X)\) count the non-loop edges of \(K_i(X)\). For \(r=|X|\),
Lemma~\ref{rrg} gives, with \(f_i=f_i(X)\) and \(e_i=e_i(X)\),
\begin{equation}\label{rrgcount}
 e_i\ge f_i-1,\qquad
 \Pal(X)=f_1+\sum_{i=1}^{r-1}(f_{i+1}-e_i)
 =f_r+r-1-\sum_{i=1}^{r-1}(e_i-f_i+1).
\end{equation}

\section{Reduction to two letters}
For a circular word \(H\) and \(a\in\wordalph(H)\), write
\[
 H=[ag_1\cdots ag_s],\qquad s=|H|_a,\qquad
 g_j\in(\wordalph(H)\setminus\{a\})^* .
\]
Label distinct gaps \(g\) by distinct nonnegative integers \(\gamma_g\),
viewed as single letters. Set \(\gamma_\eps=0\) if the empty gap occurs.
Then
\[
 G_a=[\gamma_{g_1}\cdots\gamma_{g_s}],\qquad
 |G_a|=s,\qquad |\gamma_\eps|=1\quad\text{if }aa\in\Fac(H).
\]
Let \(P_a(H)\) count the nonempty palindromic factors of \(H\)
beginning in \(a\).

\begin{lemma}\label{allgaps}
If \(H\ne H^\rev\) and every \(g_j\) is a palindrome, then
\(G_a\ne G_a^\rev\) and
\begin{equation}\label{gap}
 P_a(H)=1+\Pal(G_a),\qquad 3(P_a(H)+1)\le5s .
\end{equation}
\end{lemma}
\begin{proof}
Reversal fixes each gap and reverses their cyclic order, so
\(G_a\ne G_a^\rev\). Put \(\mathcal Q=\operatorname{pal}(G_a)\cup\{\eps\}\).
Consider
\[
 \begin{aligned}
 \Phi\colon\{p\in\operatorname{pal}(H):p[1,1]=a\}
   &\longrightarrow\mathcal Q,\\
 p=a\prod_{j=1}^k(h_ja)&\longmapsto
 q=\gamma_{h_1}\cdots\gamma_{h_k}.
 \end{aligned}
\]
In particular, \(\Phi(a)=\eps\) and \(\Phi(aa)=0\) if \(aa\in\Fac(H)\).
The occurrences of \(a\) delimit the gaps, and the labels recover them uniquely. Since \(h_j=h_j^\rev\),
\[
 p=p^\rev\iff h_j=h_{k+1-j}\ (1\le j\le k)\iff q=q^\rev.
\]
By Lemma~\ref{reflection}, every \(q\in\mathcal Q\) has length
\(k\le s-2\), so its decoding \(a\prod_{j=1}^k(h_ja)\) fits within
one turn of \(H\). Thus \(\Phi\) is bijective and
\(P_a(H)=|\mathcal Q|=1+\Pal(G_a)\).

For \(T\ge1\), put
\[
 V_T=\Bigl[\prod_{j=1}^s 1\,0^{T+\gamma_{g_j}}\Bigr],\qquad
 B_T(x_1\cdots x_k)=1\prod_{j=1}^k\bigl(0^{T+x_j}1\bigr).
\]
Since \(k\le s-2\), the two flanking zero blocks are distinct
occurrences, each of length at least \(T\). Hence
\[
 \mathcal Q\times\{0,\ldots,T\}\longrightarrow\operatorname{pal}(V_T),
 \qquad(q,u)\longmapsto 0^u B_T(q)0^u
\]
is well defined and injective. The outer zeros determine \(u\), and
the inner zero-block lengths recover \(q\). Counting also \(0,0^2,\ldots,0^T\) and applying Lemma~\ref{lsfacts} for large \(T\), we get
\[
 (T+1)P_a(H)+T\le\Pal(V_T)\le 5|V_T|/3-2
 =5sT/3+O(1).
\]
Divide by \(T\) and let \(T\to\infty\).
\end{proof}

For the rest of this section assume
\begin{equation}\label{large}
 n\ge11,\qquad W\ne W^\rev,\qquad \Pal(W)=n+L-2 .
\end{equation}

\begin{lemma}\label{levels}
For \(1\le i<L-1\), deleting the loops from \(K_i(W)\) leaves a tree.
\end{lemma}
\begin{proof}
By Lemma~\ref{lsfacts}, \(\Fac_L(W)\) is not closed under reversal
if \(w\) is primitive. If \(w=u^m\), \(m\ge2\), closure at \(L\)
would imply closure at \(|u|\le n/2\) and hence \(u^\rev\in[u]\),
contrary to \(W\ne W^\rev\).

Choose \(x\in\Fac_L(W)\) with \(x^\rev\notin\Fac_L(W)\). For
\(L-1\le i<n\), extend \(x\) to \(v\in\Fac_{i+1}(W)\). Then
\(v^\rev\notin\Fac_{i+1}(W)\), so the closed walk around \(W\) traverses the non-loop edge \([v]_R\) in only one direction. A closed walk crosses a bridge equally often in both directions, so \([v]_R\) is not a bridge. Thus, by \eqref{rrgcount},
\[
 e_i\ge f_i-1+\mathbf1_{\{i\ge L-1\}},\qquad
 n+L-2=\Pal(W)\le f_n+L-2\le n+L-2.
\]
Equality gives \(e_i=f_i-1\) for \(i<L-1\).
\end{proof}

\begin{lemma}\label{palint}
Every gap between consecutive occurrences of a letter in \(W\) is a palindrome.
\end{lemma}
\begin{proof}
Let \(aga\in\Fac(w^\omega)\), \(|g|_a=0\). If \(g\ne g^\rev\),
then there exist a possibly empty word $x$, two distinct letters $b,c$ and a word $y$ such that
\[
 g=xbycx^\rev,\qquad
 t=|x|+1\le\lfloor |g|/2\rfloor\le\lfloor(n-1)/2\rfloor<L-1.
\]
However, in \(K_t(W)\), the word \(aga\) gives a closed walk
\[
 v=[ax]_R,\quad v_1=[xb]_R,\quad\ldots,\quad
 v_2=[xc]_R,\quad [x^\rev a]_R=v,
\]
from $v$ to $v$ passing through two distinct vertices \(v_1, v_2\), since
\(|xb|_b=|xc|_b+1\). No internal vertex contains \(a\). Thus a shortest
path from \(v_1\) to \(v_2\) in \(K_t(W)-v\), together with the first and last
edges, gives a cycle of length at least three in \(K_t(W)\), contradicting Lemma~\ref{levels}.
\end{proof}

\begin{lemma}\label{two}
Under \eqref{large}, \(|\wordalph(W)|=2\). In particular, every
circularly rich word of length \(n\ge17\) uses exactly two letters.
\end{lemma}
\begin{proof}
Put \(q=|\wordalph(W)|\). Lemmas~\ref{allgaps} and~\ref{palint} give
\[
 3(\Pal(W)+q)=\sum_a3(P_a(W)+1)\le5\sum_a|W|_a=5n.
\]
Thus \(2\le q\le2+5n/3-\lfloor5n/3\rfloor<3\).
The last assertion follows from Lemma~\ref{lsfacts}.
\end{proof}

\section{Binary morphisms and terminal circular words}\label{binary}
Throughout this section \(W\ne W^\rev\) is binary, of arbitrary length.
Recall that \(W\) is terminal if \(00,11\in\Fac(W)\). Put
\[
 N_i=|W|_i,\qquad d_i=5N_i-3(P_i(W)+1),\qquad
 D=d_0+d_1=5|W|-3(\Pal(W)+2).
\]
We have \(N_i\ge3\), since a binary circular word with at most two
occurrences of one letter is conjugate to its reversal. All gaps are
palindromes, so \(d_i\ge0\) by \eqref{gap}. Consequently,
\begin{equation}\label{def}
 D\le2\quad\Longleftrightarrow\quad
 \Pal(W)=\lfloor5|W|/3\rfloor-2 .
\end{equation}

\begin{lemma}\label{parsing}
If \(W\) is nonterminal, there is a unique pair \((i,V)\) such that
\(W=L_iV\). Moreover, \(V\ne V^\rev\) and \(|V|<|W|\).
\end{lemma}
\begin{proof}
If \(W\) is nonterminal, then exactly one of \(00,11\) is absent. Denote the missing factor by \(jj\) and put
\(i=1-j\). Of the two standard Sturmian morphisms, only \(L_i\)
can give \(W\), since every image under \(L_j\) avoids \(ii\).

Each \(j\) is paired with the preceding \(i\). The remaining letters
\(i\) form singleton blocks. Reading the blocks in cyclic order gives
\[
 \delta_i:\quad ij\mapsto j,\quad i\mapsto i,\qquad
 L_i\delta_i(W)=W,\quad \delta_i(L_iV)=V .
\]
A change of origin rotates the sequence of blocks. Thus \(\delta_i\)
is well defined on conjugacy classes and \(L_i\) is injective.
Since \((L_i(u)i)^\rev=L_i(u^\rev)i\), we have
\[
 (L_iV)^\rev=L_i(V^\rev),\qquad
 W\ne W^\rev\iff V\ne V^\rev,\qquad |W|-|V|=N_j(V)>0 .
\]
\end{proof}

\begin{lemma}\label{descent}
Let \(W=L_iV\) and \(j=1-i\). For \(X=N,d\),
\begin{equation}\label{lift}
 (X_i(W),X_j(W))=(X_i(V)+X_j(V),X_j(V)).
\end{equation}
In particular, the inverse map preserves the condition \(D\le2\).
If \(D(W)\le2\), then \(W=L_\alpha T\) for a unique terminal
circular word \(T\) and a unique \(\alpha\in\{0,1\}^*\), with
\(0\le D(T)\le D(W)\).
\end{lemma}
\begin{proof}
The formula for \(N\) follows from \(L_i(i)=i\), \(L_i(j)=ij\).
Every \(i\) starts a block. Thus each palindrome beginning in \(i\)
has the unique form \(L_i(u)i\), with \(u=u^\rev\), possibly empty.
For a palindrome \(p\) beginning in \(j\), we have
\(ipi=L_i(u)i\) for a unique palindrome \(u\) beginning in \(j\).
Both correspondences are bijective in the periodic extensions, where
all palindromes fit within one turn by Lemma~\ref{reflection}. Hence
\[
 P_i(W)=1+\Pal(V),\qquad P_j(W)=P_j(V).
\]
Substitution gives \eqref{lift} for \(d\), and
\[
 0\le D(\delta_i W)=D(W)-d_j(V)\le D(W) .
\]
By Lemma~\ref{parsing}, each inverse step strictly decreases the length
and determines the last morphism. The process therefore stops at a
terminal word. No terminal word is an image under either morphism.
Successive cancellation gives, for terminal \(T,S\) distinct from
their respective reversals,
\begin{equation}\label{unique}
 L_\alpha T=L_\beta S\quad\Longleftrightarrow\quad
 (T,\alpha)=(S,\beta).
\end{equation}
\end{proof}

For \(j=1-i\), write the gaps of \(W\) at \(i\) as
\[
 W=[ij^{h_1}ij^{h_2}\cdots ij^{h_s}],\qquad
 s=N_i,\qquad G_i=[h_1,\ldots,h_s].
\]
Here we take \(\gamma_{j^h}=h\) for \(h\ge0\). In particular,
\(ii\) gives the letter \(0\) in \(G_i\).

\begin{lemma}\label{lengths}
If \(T\ne T^\rev\) is terminal and \(D(T)\le2\), then for \(i=0,1\),
\[
 |\wordalph(G_i)|\ge3.
\]
Equivalently, the maximal blocks of each letter have at least two
distinct positive lengths.
\end{lemma}
\begin{proof}
Otherwise, for some \(i\) we have \(\wordalph(G_i)=\{0,A\}\)
with \(A\ge2\), since both \(ii\) and \(jj\) occur. Contract each
maximal block \(j^A\) to \(j\), obtaining \(V\).
Expansion commutes with reversal, so \(V\ne V^\rev\).
Let \(\mathcal P_j(X)=\{p\in\operatorname{pal}(X):p[1,1]=j\}\).
For \(p\in\mathcal P_j(T)\), let \(b(p)\) be the length of its initial
\(j\)-block and \(\rho(p)\) the word obtained by contracting each
\(j\)-block to \(j\).
Then
\[
 \mathcal P_j(T)\longrightarrow\mathcal P_j(V)\times\{1,\ldots,A\},
 \qquad p\longmapsto(\rho(p),b(p))
\]
is a bijection. Indeed, \(j^b\leftrightarrow(j,b)\). Every other
\(p\) has two end blocks of length \(b=b(p)\) and all internal
\(j\)-blocks have length \(A\). For the inverse, given \((q,b)\) with \(q\ne j\),
expand the first and last \(j\) in \(q\) to \(j^b\) and each internal
\(j\) to \(j^A\), since \(jj\notin\Fac(V)\). Both operations preserve palindromicity
in the periodic extensions. By Lemma~\ref{reflection}, each resulting
palindrome fits within one turn.
Thus
\[
 N_j(T)=A N_j(V),\qquad P_j(T)=A P_j(V),
\]
\[
 2\ge D(T)\ge d_j(T)=A d_j(V)+3(A-1)\ge3,
\]
a contradiction.
\end{proof}

\begin{lemma}\label{smallbinary}
Let \(H\ne H^\rev\) be a circular word over any alphabet, of length
\(s\in\{6,8,9\}\). Then
\[
 \Pal(H)=\lfloor5s/3\rfloor-2
 \quad\Longrightarrow\quad |\wordalph(H)|=2.
\]
\end{lemma}
\begin{proof}
Put \(\ell=\lfloor2s/3\rfloor\) and \(\tau(a)=a*\). We have
\[
 2\ell=\lfloor4s/3\rfloor,\qquad
 \Fac_{2\ell}(\tau(H))=
 \{x_1*\cdots x_\ell*,\,*x_1*\cdots*x_\ell:
                   x_1\cdots x_\ell\in\Fac_\ell(H)\}.
\]
If \(\Fac_\ell(H)\) were closed under reversal, so would be
\(\Fac_{2\ell}(\tau(H))\). Since \(2s\ge12\), Lemma~\ref{lsfacts}
would give \(\tau(H)=\tau(H)^\rev\) in the primitive case.
In the imprimitive case, closure passes to the length of the primitive
root, at most \(s\le2\ell\), with the same conclusion.
Erasing \(*\) gives \(H=H^\rev\), a contradiction.

Thus \(\Fac_\ell(H)\) is not closed under reversal. Since
\[
 \Pal(H)=s+\ell-2,\qquad
 \lfloor(s-1)/2\rfloor<\ell-1,
\]
the edge count in Lemma~\ref{levels} gives \(e_i=f_i-1\) for
\(1\le i<\ell-1\). Lemmas~\ref{palint} and~\ref{two} now apply
with the same proofs.
\end{proof}

Let \(T\ne T^\rev\) be terminal with \(D(T)\le2\).
For \(s=N_i(T)\), Lemmas~\ref{allgaps} and~\ref{lengths} give
\[
 G_i\ne G_i^\rev,\qquad |\wordalph(G_i)|\ge3,\qquad
 d_i=5s-3(\Pal(G_i)+2)\in\{0,1,2\}.
\]
Hence \(\Pal(G_i)=\lfloor5s/3\rfloor-2\).
By Lemmas~\ref{two} and~\ref{smallbinary},
\begin{equation}\label{sizes}
 s\in\{3,4,5,7,10\},\qquad d_i\equiv2s\pmod3,\qquad
 d_i=0\Rightarrow s=3,\quad d_i=1\Rightarrow s=5.
\end{equation}

\begin{lemma}\label{zero}
The terminal classes \(T\ne T^\rev\) with \(D(T)\le2\) and \(d_0d_1=0\)
are precisely the first four orbits in Table~\ref{tab:seeds}.
\end{lemma}
\begin{proof}
Assume \(d_1=0\). By \eqref{sizes}, \(N_1=3\). The gaps at \(1\)
are distinct by Lemma~\ref{lengths} and include \(0\). Up to reversal,
\[
 G_1=[0,z,y],\qquad T=[0^z10^y11],\qquad 1\le y<z .
\]
Conversely, every such \(T\) is terminal and \(G_1\ne G_1^\rev\),
so \(T\ne T^\rev\). Since \(\Pal(G_1)=3\), we have \(d_1=0\).
The palindromes in \(T\), grouped by the number of ones, are
\[
 \{0^a:1\le a\le z\},\quad
 \{0^a10^a:0\le a\le y\},\quad
 \{0^a110^a:0\le a\le y\}\cup\{10^y1,10^z1\}.
\]
Three ones would require two equal gaps. Thus
\[
 \Pal(T)=z+2y+4,\qquad D(T)=2z-y-3,
\]
\[
 D(T)\le2
 \iff y+1\le z\le (y+5)/2
 \iff (y,z)\in\{(1,2),(1,3),(2,3),(3,4)\}.
\]
\end{proof}

\begin{lemma}\label{positive}
The terminal classes \(T\ne T^\rev\) with \(D(T)\le2\) and \(d_0d_1>0\)
are precisely the last two orbits in Table~\ref{tab:seeds}.
\end{lemma}
\begin{proof}
By \eqref{sizes}, for both \(i=0,1\),
\[
 d_i=1,\qquad N_i=5,\qquad \Pal(G_i)=6.
\]
By Lemma~\ref{reflection}, palindromes in \(G_i\) have length at most
three. On five cyclic positions each equal pair gives at most one
palindrome of length two or three. If every letter occurred at most
twice, then, with \(k=|\wordalph(G_i)|\),
\[
 \Pal(G_i)\le k+(5-k)=5.
\]
Thus the multiplicities are \(3,1,1\), say \(A,A,A,B,C\).
Adjacent \(B,C\) would give only \(AA,AAA\) beyond the letters. Hence,
up to interchanging \(B,C\),
\[
 G_i=[AABAC],\qquad
 \operatorname{pal}(G_i)=\{A,B,C,AA,ABA,ACA\}.
\]
The number \(r\) of maximal blocks of each letter is the number of
positive entries of either gap word. Since
\(3A+B+C=5\) and \(0\in\{A,B,C\}\),
\[
 \begin{array}{c|c|c}
 A&\{B,C\}&r\\\hline
 0&\{1,4\}\text{ or }\{2,3\}&2\\
 1&\{0,2\}&4
 \end{array}
\]
If \(r=2\), the two positive gaps in each \(G_i\) are nonadjacent.
Both \(i\)-blocks therefore have length at least two, so their lengths
are \(2,3\). Starting at \(000\) gives
\[
 T\in\{[0001100111],[0001110011]\}.
\]
If \(r=4\), the block lengths of each letter are \(2,1,1,1\).
The gaps \(0,2\) are adjacent exactly when the blocks \(00,11\)
are consecutive. Starting at \(00\), the block \(11\) must therefore
be the second or third block of ones. Hence
\[
 T\in\{[0010101101],[0010110101]\}.
\]
Conversely, both gap words of each listed class have the form
\([AABAC]\). No reflection of five positions fixes both singletons.
Thus \(T\ne T^\rev\) and \(d_i=25-3(6+2)=1\) for both letters.
\end{proof}

For \(w\) in rows one, five and six of Table~\ref{tab:seeds},
\([\sigma(w)]=[w^\rev]\). In the other rows \(N_0\ne N_1\).
The last two orbits differ in their numbers of blocks. Thus the six
orbits are disjoint and comprise \(2+4+4+4+2+2=18\) classes.

\begin{table}[!ht]
\centering
\caption{Terminal classes \(T=[w]\ne T^\rev\) with \(D(T)\le2\).
The counts and defects refer to the displayed representative.}\label{tab:seeds}
\begin{tabular}{@{}cccccc@{}}\toprule
\(w\)&\(|w|\)&\((N_0,N_1)\)&\(\Pal(T)\)&\((d_0,d_1)\)&\(|\mathcal O(w)|\)\\\midrule
\(001011\)&6&\((3,3)\)&8&\((0,0)\)&2\\
\(0001011\)&7&\((4,3)\)&9&\((2,0)\)&4\\
\(00010011\)&8&\((5,3)\)&11&\((1,0)\)&4\\
\(0000100011\)&10&\((7,3)\)&14&\((2,0)\)&4\\\midrule
\(0001100111\)&10&\((5,5)\)&14&\((1,1)\)&2\\
\(0010101101\)&10&\((5,5)\)&14&\((1,1)\)&2\\\bottomrule
\end{tabular}
\end{table}

\section{Classification and enumeration}\label{classification}

\subsection{Admissible sequences}\label{admissible}
\begin{proof}[Proof of Theorem~\ref{main}]
Let \(n=9\) or \(n\ge11\), and suppose \(W\ne W^\rev\). By
Lemmas~\ref{two} and~\ref{smallbinary}, \(\Pal(W)=n+L-2\) implies
that \(W\) is binary. On its two letters, \eqref{def} gives
\[
 \Pal(W)=n+L-2\quad\Longleftrightarrow\quad D(W)\le2 .
\]
By Lemmas~\ref{descent}, \ref{zero} and~\ref{positive}, every such
\(W\) has a unique decomposition \(W=L_\alpha T\) with \(T\) in
Table~\ref{tab:seeds}. For the last two rows,
\[
 |T|=10,\qquad (d_0,d_1)=(1,1)
 \quad\Longrightarrow\quad D(L_iT)=3\quad(i=0,1).
\]
Here \(n\ne10\), so \(\alpha\ne\eps\) would be necessary.
Since \(D\) is nondecreasing by \eqref{lift}, neither row contributes.

For \(|T|=6\), both morphisms fix \((0,0)\). For rows two to four,
in the order \(i,j\) of Theorem~\ref{main}, \eqref{lift} gives
\[
 (t,0)\xrightarrow{\,L_i^k\,}(t,0)\xrightarrow{\,L_j\,}(t,t),
 \qquad D(L_{i^k j\beta}T)\ge3t\quad(\beta\ne\eps),
 \qquad t=d_i(T)\in\{1,2\}.
\]
Thus, for these three rows,
\[
 D(L_\alpha T)\le2
 \quad\Longleftrightarrow\quad
 \alpha=i^k\ \text{ or }\ (t=1\ \text{ and }\ \alpha=i^k j),
 \qquad k\ge0 .
\]
Conversely, every listed image of length \(n\) has \(D\le2\) and
differs from its reversal by Lemma~\ref{parsing}. By \eqref{unique}
all images are distinct. For \(n\ge17\), Lemma~\ref{lsfacts} gives
\(M(n)=n+L-2\) and excludes \(W=W^\rev\).
\end{proof}

\subsection{Enumeration}\label{enumeration}
\begin{proof}[Proof of Corollary~\ref{count}]
Choosing the two letters and applying Theorem~\ref{main} gives
\[
 E_q(n)=\binom q2 E_2(n),\qquad
 E_2(n)=\sum_T\#\{\alpha\in\mathcal A(T):|L_\alpha T|=n\}.
\]
The orbit sizes are given in Table~\ref{tab:seeds}.

For each \(T\) of length six, put \((N_0,N_1)=3(u,v)\).
By \eqref{lift}, starting at \((1,1)\), we have
\[
 L_0:(u,v)\mapsto(u+v,v),\qquad L_1:(u,v)\mapsto(u,u+v).
\]
These maps preserve the gcd. Subtracting the smaller entry from the
larger takes every coprime positive pair uniquely back to \((1,1)\).
Hence these two classes contribute only at \(n=3m\), giving
\[
 2\,\#\{1\le u<m:\gcd(u,m-u)=1\}=2\varphi(m).
\]

For the remaining classes, \eqref{lift} gives the following table
for \(k\ge0\). Each row contributes four classes at each indicated length.
\[
\begin{array}{ccccc}
\toprule
 |T| & \alpha & (N_i,N_j)(L_\alpha T) & n & n\bmod 6\\
\midrule
 7  & i^k   & (4+3k,3)    & 7+3k  & 1,4\\
 10 & i^k   & (7+3k,3)    & 10+3k & 1,4\\
 8  & i^k   & (5+3k,3)    & 8+3k  & 2,5\\
 8  & i^k j & (5+3k,8+3k) & 13+6k & 1\\
\bottomrule
\end{array}
\]
Within each row \(n\) determines \(k\), and \eqref{unique} separates
the rows. For \(n\ge17\), the numbers of contributing rows for
\(n\bmod6=0,1,\ldots,5\) are \(0,3,1,0,2,1\), respectively.
\end{proof}

\subsection{Linear representatives}
\begin{corollary}\label{cuts}
Every representative of a circularly rich word is rich. Equivalently,
for \(n=|w|\ge1\),
\[
 \Pal(w)<n\quad\Longrightarrow\quad\Pal([w])<M(n).
\]
\end{corollary}
\begin{proof}
Let \(n\ge3\), as the cases \(n=1,2\) are immediate.
The examples \([0^{n-1}1]\) for odd \(n\) and \([0^{n-2}11]\)
for even \(n\) give \(M(n)\ge\lfloor3n/2\rfloor\).

If \(W=W^\rev\), reversal acts on the \(d\mid n\) distinct conjugates
by \(t\mapsto c-t\bmod d\), with at most two fixed points. By
\eqref{rrgcount},
\begin{equation}\label{sym}
 \Pal(W)\le f_n(W)+n-1\le n+\lfloor d/2\rfloor\le\lfloor3n/2\rfloor.
\end{equation}
For a maximizer, equality forces \(d=n\) and \(e_i=f_i-1\) for
\(1\le i<n\). Thus deleting the loops leaves a tree in \(K_i(W)\)
and in each connected subgraph \(K_i(w)\), \(w\in W\). By
\eqref{rrgcount}, \(\Pal(w)=f_n(w)+n-1=n\).

If \(W\ne W^\rev\), then \(\tau(W)\ne\tau(W)^\rev\) for
\(\tau(a)=a*\). At \(*\), \(G_*\) is \(W\) up to relabelling. Lemma~\ref{allgaps} gives
\begin{equation}\label{asym}
 3(\Pal(W)+2)=3(P_*(\tau(W))+1)\le5n.
\end{equation}
For a maximizer, comparison with \(\lfloor3n/2\rfloor\) and
Lemma~\ref{lsfacts} give
\[
 n=9\ \text{or}\ n\ge11,\qquad \Pal(W)=n+L-2.
\]
By Section~\ref{admissible} and Lemma~\ref{zero}, up to reversal
and exchange of letters,
\[
 W=L_\alpha T,\qquad T=[0^z10^y11],\qquad y<z\le y+2.
\]

Every representative of \(T\) is rich by the complete return criterion.
Indeed, the three gaps \(0,y,z\) are distinct, and only one \(1\) is
flanked by zeros. Thus every palindrome containing a \(1\), except \(1\)
itself, occurs only once around \(T\). Complete returns to \(1\) are
palindromes. Within one zero block a complete return to \(0^b\)
is \(0^{b+1}\). For \(b\le y\), both zero blocks contain \(0^b\), so a
return crossing a block boundary is \(0^b1^a0^b\), \(a\in\{1,2\}\).
For \(y<b\le z\), such a return would have length
\[
 |T|-z+2b>|T|,\qquad 2b\ge 2y+2>z.
\]

Let \(v\) be a rich binary word and \(j=1-i\). Each position introduces one new
palindrome, so exactly \(|v|_j\) distinct palindromes end in \(j\).
Parsing \(L_i(v)i\) as in Lemma~\ref{descent} gives
\[
 \Pal(L_i(v)i)=1+\Pal(v)+|v|_j=|L_i(v)i|.
\]
Every cut starts at a block boundary or one letter later. Hence
\[
 L_iV\subseteq\bigcup_{v\in V}\Fac_{|L_i(v)|}\bigl(L_i(v)i\bigr)
\]
for every binary circular word \(V\). Richness is inherited by factors, so
induction on \(|\alpha|\) proves the assertion.
\end{proof}

\section{Short circular words}\label{short}
Let \(s_k(n)\) and \(a_k(n)\) count circularly rich words using all
\(k\) letters of a fixed alphabet, with \(W=W^\rev\) and \(W\ne W^\rev\),
respectively. Then
\[
 c_k(n)=s_k(n)+a_k(n),\qquad
 E_q(n)=\sum_{k=1}^{\min(n,q)}\binom qk c_k(n).
\]
The cases \(n=1,2\) are immediate. For \(n\ge3\), \eqref{sym},
\eqref{asym}, the examples above and Lemma~\ref{lsfacts} yield
\[
 M(n)=\max\{\lfloor3n/2\rfloor,n+L-2\}.
\]
If \(n\ge3\) and \(W=W^\rev\) attains \(M(n)\), equality in \eqref{sym} gives
\[
 \#\{v\in W:v=v^\rev\}=2f_n(W)-n=\gcd(2,n).
\]
Put \(h=\lceil n/2\rceil\). A palindrome of length \(n\) is determined
by its prefix of length \(h\). For each partition \(\pi\) of
\(\{1,\ldots,h\}\) into \(k\) blocks, form \(u_\pi\) by labelling the
blocks in order of first occurrence. Each partition admits \(k!\)
labellings, giving
\[
 v_\pi=u_\pi\bigl(u_\pi[1,\lfloor n/2\rfloor]\bigr)^\rev,\qquad
 s_k(n)=\frac{k!}{\gcd(2,n)}
 \sum_{\pi}\mathbf1_{\{\Pal([v_\pi])=M(n)\}} .
\]
For \(W\ne W^\rev\) only \(n=9\) and \(n\ge11\) can contribute.
By Section~\ref{admissible}, at \(n=9\) only \(|T|=6\) and one
morphism are possible. Hence
\[
 \{W\text{ on }\{0,1\}:|W|=9,\ W\ne W^\rev,\ \Pal(W)=13\}
 =\mathcal O(L_0(001011))=\mathcal O(000100101).
\]
By Section~\ref{enumeration}, \(a_k(n)=0\) for \(k\ne2\).
The nonzero values for \(n<17\) are
\[
\begin{array}{c|rrrrrrr}
 n&9&11&12&13&14&15&16\\ \hline
 a_2(n)&4&4&4&12&4&8&8
\end{array}
\]
Table~\ref{tab:small} follows by summing over partitions for \(h\le8\). At \(n=16\), \(99\) of the
\(127\) two-block partitions of eight positions contribute. The terminal
orbits of lengths \(7,10\) give four classes each. Hence
\[
 E_2(16)=s_2(16)+a_2(16)=99+4+4=107,
\]
so the cutoff in Corollary~\ref{count} is sharp.

\begin{table}[!htb]
\centering
\caption{Small lengths. Dashes denote zero. Here \(c_k(n)=0\) for \(k>8\).}
\label{tab:small}
\begin{tabular}{@{}rr|rrrrrrrr@{}}\toprule
\(n\)&\(M(n)\)&\(c_1\)&\(c_2\)&\(c_3\)&\(c_4\)&\(c_5\)&\(c_6\)&\(c_7\)&\(c_8\)\\\midrule
1&1&1&--&--&--&--&--&--&--\\
2&2&1&1&--&--&--&--&--&--\\
3&4&--&2&--&--&--&--&--&--\\
4&6&--&1&--&--&--&--&--&--\\
5&7&--&6&6&--&--&--&--&--\\
6&9&--&2&3&--&--&--&--&--\\
7&10&--&14&30&24&--&--&--&--\\
8&12&--&6&15&12&--&--&--&--\\
9&13&--&32&108&168&120&--&--&--\\
10&15&--&12&48&84&60&--&--&--\\
11&16&--&66&318&792&1080&720&--&--\\
12&18&--&29&147&396&540&360&--&--\\
13&19&--&134&864&3000&6240&7920&5040&--\\
14&21&--&54&384&1440&3120&3960&2520&--\\
15&23&--&8&--&--&--&--&--&--\\
16&24&--&107&972&4764&14160&27000&32760&20160\\\bottomrule
\end{tabular}
\end{table}

\newpage
\section*{Declaration of generative AI use}
The author used ChatGPT (OpenAI) to explore conjectures, develop and check
proofs, write code for finite enumerations, and draft and revise the text.
The author reviewed successive drafts and directed the revisions. The author takes responsibility for the
content of the manuscript.

\bibliographystyle{abbrv}
\bibliography{biblio}
\end{document}